\documentclass[11pt,a4paper]{article}

\usepackage[margin=1in]{geometry}
\usepackage{amsmath,amssymb,amsthm,mathtools}
\usepackage{enumitem}
\usepackage{tikz}
\usepackage{hyperref}

\hypersetup{
    colorlinks=true,
    linkcolor=blue!60!black,
    citecolor=blue!60!black,
    urlcolor=blue!60!black
}

\newtheorem{theorem}{Theorem}[section]
\newtheorem{lemma}[theorem]{Lemma}
\newtheorem{proposition}[theorem]{Proposition}

\theoremstyle{definition}

\newtheorem{conjecture}[theorem]{Conjecture}
\theoremstyle{remark}
\newtheorem{remark}[theorem]{Remark}
\newtheorem{question}[theorem]{Question}

\newcommand{\dist}{\operatorname{dist}}
\newcommand{\wmax}{w_{\max}}

\title{Disproving the Vertex-Weighted Graph Burning Conjecture\\and Tighter General Upper Bounds}

\author{
    Tianxing Yu\thanks{Peking University. Email: \texttt{2500015471@stu.pku.edu.cn}.}
}

\date{December 2026}

\begin{document}

\maketitle

\begin{abstract}
In vertex-weighted graph burning, introduced recently by Abdoli Masinan, Ataiy, Mehrabiun, and Rahmani (\texttt{arXiv:2612.02839}), each vertex $v$ of a connected graph $G$ of order $n$ carries a positive integer transmission delay $w(v)$ with maximum delay $\wmax = \max_{v \in V(G)} w(v)$. At most one inactive source is activated per round, and any vertex first activated in round $t$ transmits fire to all its neighbors in round $t + w(v)$. Letting $b_w(G)$ denote the minimum number of rounds required to activate every vertex, Abdoli Masinan et al.\ proved $b_w(G) < 2\sqrt{n\wmax}$ in general, established $b_w(G) \le (1+o(1))\sqrt{n\wmax}$ when $\wmax = o(n)$, and proposed the natural weighted analogue of the Burning Number Conjecture (Conjecture~3.3): $b_w(G) \le \lceil\sqrt{n\wmax}\rceil$ for every connected vertex-weighted graph $G$.

We disprove this conjecture. Specifically, we construct a family of uniformly weighted trees showing that the conjecture fails for every integer $\wmax \ge 5$, starting at order $n = 20$ and $\wmax = 5$ where $b_w(G) = 11 > 10 = \lceil\sqrt{20 \cdot 5}\rceil$. An exhaustive computer verification confirms that $n = 20$ is the exact minimum counterexample order and that there are exactly two non-isomorphic tree counterexamples of order $20$. Extending our construction to $q$-legged comb-like trees ($q \ge 2$), we further prove that:
\begin{enumerate}[label=(\roman*), leftmargin=2em, itemsep=2pt]
    \item $\limsup_{n,\wmax \to \infty} b_w(G)/\sqrt{n\wmax} \ge 4/\sqrt{15} \approx 1.0328 > 1$, demonstrating that the hypothesis $\wmax = o(n)$ in the asymptotic bound $(1+o(1))\sqrt{n\wmax}$ is essential;
    \item even in the regime $\wmax = o(n)$ (for any $\wmax = \Theta(n^\alpha)$ with $\alpha \in (1/3, 1)$), the additive excess $b_w(G) - \lceil\sqrt{n\wmax}\rceil$ can grow arbitrarily large.
\end{enumerate}
On the positive side, we tighten the unconditional general upper bound from $2\sqrt{n\wmax}$ to an elementary bound $b_w(G) \le \lceil(\sqrt{8n\wmax + \wmax^2} - \wmax)/2\rceil \le \lceil\sqrt{2n\wmax}\rceil$. Balancing this bound with a spanning-tree subdivision rounding lemma yields $b_w(G) \le \frac{\sqrt{66} + 2\sqrt{3}}{9}\sqrt{n\wmax} + 1 \approx 1.2876\sqrt{n\wmax} + 1$ for all $n, \wmax \ge 1$, and an unconditional asymptotic upper bound of $\frac{\sqrt{7}+1}{3} \approx 1.2153$.
\end{abstract}


\section{Introduction}

Graph burning, introduced by Bonato, Janssen, and Roshanbin~\cite{BJR2016}, models the spread of contagion or influence across a graph in discrete rounds. Starting with all vertices inactive, in each round one inactive vertex may be chosen as a fire source and activated, while fire simultaneously spreads from every previously activated vertex to all its neighbors. The \emph{burning number} $b(G)$ is the minimum number of rounds required to activate every vertex of $G$. The celebrated \emph{Burning Number Conjecture}~\cite{BJR2016} asserts that every connected graph $G$ of order $n$ satisfies $b(G) \le \lceil \sqrt{n} \rceil$. Despite major progress---including upper bounds of $\lceil\sqrt{3n/2}\rceil + O(1)$ by Land and Lu~\cite{LL2016} and Bessy et al.~\cite{BBJRR2018}, $\sqrt{4n/3} + 1$ by Bastide et al.~\cite{BBBCKPR2023}, and the asymptotic resolution $b(G) \le (1 + o(1))\sqrt{n}$ by Norin and Turcotte~\cite{NT2024}---the finite conjecture remains open.

Recently, Abdoli Masinan, Ataiy, Mehrabiun, and Rahmani~\cite{AAMR2026} introduced \emph{vertex-weighted graph burning}, in which every vertex $v$ of a connected graph $G$ has a positive integer transmission delay $w(v) \in \mathbb{Z}_{>0}$. A vertex first activated in round $t$ transmits fire to all its neighbors in round $t + w(v)$; at most one vertex that is inactive at the start of round $t$ may be selected as a source in round $t$, and source selection and transmission occur concurrently~\cite[Definition~2.1]{AAMR2026}. The \emph{vertex-weighted burning number} $b_w(G)$ is the minimum completion round over all legal schedules.

Writing $\wmax = \max_{v \in V(G)} w(v)$, Abdoli Masinan et al.\ established the following bounds for every connected vertex-weighted graph $G$ of order $n$:
\begin{itemize}[leftmargin=2em, itemsep=2pt]
    \item $b_w(G) < 2\sqrt{n\wmax}$ for all $n$ and $w$~\cite[Theorem~3.2]{AAMR2026};
    \item $b_w(G) \le \lceil\sqrt{n\wmax}\rceil$ whenever $G$ has a Hamiltonian path~\cite[Corollary~B.3]{AAMR2026};
    \item $b_w(G) \le (1 + o(1))\sqrt{n\wmax}$ as $n \to \infty$ under the condition $\wmax = o(n)$~\cite[Theorem~3.6]{AAMR2026}.
\end{itemize}
Motivated by the classical Burning Number Conjecture, they formulated the following main open problem~\cite[Conjecture~3.3]{AAMR2026}:

\begin{conjecture}[Abdoli Masinan, Ataiy, Mehrabiun, and Rahmani~\cite{AAMR2026}]\label{conj:vwbc}
For every connected vertex-weighted graph $G$ of order $n$,
\[
b_w(G) \le \left\lceil \sqrt{n\wmax} \right\rceil.
\]
\end{conjecture}

In this paper, we refute Conjecture~\ref{conj:vwbc} in strong quantitative forms and substantially sharpen the unconditional upper bound $b_w(G) < 2\sqrt{n\wmax}$. Our main results are summarized below.

\begin{theorem}\label{thm:main-counterexamples}
Conjecture~\ref{conj:vwbc} is false. More precisely:
\begin{enumerate}[label=(\alph*), leftmargin=2em, itemsep=2pt]
    \item Let $H$ be any connected graph of order $4$, and let $G = H \odot 2P_2$ be the $20$-vertex graph obtained by attaching two pendant paths of length $2$ to each vertex of $H$, with uniform delay $w(v) \equiv 5$. Then $b_w(G) = 11 > 10 = \lceil\sqrt{20 \cdot 5}\rceil$.
    \item For every integer $W \ge 5$, there exists a tree $T(W)$ of order $n = 4W$ with uniform delay $w \equiv W$ such that $b_w(T(W)) \ge 2W + 1 > 2W = \lceil\sqrt{nW}\rceil$.
\end{enumerate}
\end{theorem}

Moreover, an exhaustive computational check over all unlabeled trees of order $n \le 20$ (Section~\ref{sec:minimality}) establishes that Conjecture~\ref{conj:vwbc} holds for every connected graph of order $n \le 19$ with arbitrary positive integer delays, and that the two trees $P_4 \odot 2P_2$ and $K_{1,3} \odot 2P_2$ at $W = 5$ are the unique tree counterexamples of minimum order $n = 20$.

Our second result generalizes the construction of Theorem~\ref{thm:main-counterexamples} to arbitrary leg length $q \ge 2$, revealing that Conjecture~\ref{conj:vwbc} fails both multiplicatively when $\wmax = \Theta(n)$ and by an unbounded additive amount even when $\wmax = o(n)$.

\begin{theorem}\label{thm:asymptotic-lb}
For every integer $q \ge 2$ and every integer $W \ge 1$, setting $s = \lfloor \frac{2q-1}{4}W \rfloor + 1$, there exists a tree $T^{(q)}_s$ of order $n = (2q+1)s$ with uniform delay $w \equiv W$ satisfying $b_w(T^{(q)}_s) \ge qW + 1$. Consequently:
\begin{enumerate}[label=(\alph*), leftmargin=2em, itemsep=2pt]
    \item Taking $q = 2$ and letting $W \to \infty$, we obtain
    \[
    \limsup_{n, \wmax \to \infty} \frac{b_w(G)}{\sqrt{n\wmax}} \ge \frac{4}{\sqrt{15}} \approx 1.0328 > 1.
    \]
    In particular, the assumption $\wmax = o(n)$ in Theorem~3.6 of~\cite{AAMR2026} cannot be omitted.
    \item Whenever $W > 4(2q+1)$, we have
    \[
    b_w(T^{(q)}_s) - \left\lceil \sqrt{nW} \right\rceil \ge 1 + \left\lfloor \frac{W - 4(2q+1)}{8q} \right\rfloor.
    \]
    In particular, for every $\alpha \in (\tfrac{1}{3}, 1)$ there exist connected vertex-weighted graphs with $\wmax = \Theta(n^\alpha) = o(n)$ and $b_w(G) - \lceil\sqrt{n\wmax}\rceil = \Omega\!\left(n^{(3\alpha - 1)/2}\right) \to \infty$.
\end{enumerate}
\end{theorem}

Finally, we improve the unconditional upper bound $b_w(G) < 2\sqrt{n\wmax}$ of~\cite[Theorem~3.2]{AAMR2026}.

\begin{theorem}\label{thm:upper-bounds}
For every connected vertex-weighted graph $G$ of order $n \ge 1$ with maximum delay $W = \wmax \ge 1$:
\begin{enumerate}[label=(\alph*), leftmargin=2em, itemsep=2pt]
    \item (Elementary bound)
    \[
    b_w(G) \le \min\!\left(n,\; \left\lceil \frac{\sqrt{8nW + W^2} - W}{2} \right\rceil\right) \le \left\lceil \sqrt{2nW} \right\rceil.
    \]
    \item (Unconditional improved constant)
    \[
    b_w(G) \le \frac{\sqrt{66} + 2\sqrt{3}}{9}\sqrt{nW} + 1 \approx 1.2876\sqrt{nW} + 1.
    \]
    \item (Unconditional asymptotic constant) Without any assumption on the ratio $\wmax / n$,
    \[
    \limsup_{n\wmax \to \infty} \frac{b_w(G)}{\sqrt{n\wmax}} \le \frac{\sqrt{7} + 1}{3} \approx 1.2153.
    \]
\end{enumerate}
\end{theorem}

\section{Preliminaries}\label{sec:prelim}

Throughout, $G = (V, E)$ denotes a finite, simple, connected graph of order $n = |V|$, and $\dist_G(u,v)$ denotes the shortest-path distance in $G$. For $u \in V$ and integer $r \ge 0$, let $B_r(u) = \{x \in V : \dist_G(u, x) \le r\}$ be the closed ball of radius $r$ centered at $u$. When $w(v) = W$ for all $v \in V$, we write $b_W(G)$ for $b_w(G)$.

As observed in~\cite{AAMR2026}, removing edges or increasing vertex weights can only increase directed weighted distances~\cite[Definition~2.2]{AAMR2026}, so for any spanning tree $T$ of $G$ and $W = \wmax$,
\begin{equation}\label{eq:reduction}
b_w(G) \le b_W(T).
\end{equation}
For completeness, we record the exact ball-covering characterization of $b_W(G)$ directly from Definition~2.1 of~\cite{AAMR2026}, carefully accounting for the rule that at most one \emph{inactive} vertex may be chosen as a source in each round.

\begin{proposition}\label{prop:ball-cover}
Let $G = (V, E)$ be a connected graph with uniform vertex delay $W \ge 1$, and let $k \ge 1$ be an integer. Then $b_W(G) \le k$ if and only if there exist vertices $u_1, \dots, u_k \in V$ (not necessarily distinct) such that
\begin{equation}\label{eq:ball-cover}
V = \bigcup_{i=1}^{k} B_{r_i}(u_i), \qquad \text{where } r_i = \left\lfloor \frac{k - i}{W} \right\rfloor.
\end{equation}
\end{proposition}

\begin{proof}
Suppose first that a legal burning schedule activates all of $V$ by round $k$. Let $I \subseteq \{1, \dots, k\}$ be the set of rounds in which a source $u_i$ is selected, and assign arbitrary vertices $u_i \in V$ for $i \in \{1, \dots, k\} \setminus I$. Because a vertex first activated in round $t$ transmits to its neighbors in round $t + W$, an easy induction on rounds shows that the activation round of any vertex $x \in V$ is $\min_{i \in I}(i + W \cdot \dist_G(u_i, x))$. Since this minimum is at most $k$, there exists $i \in I$ with $W \cdot \dist_G(u_i, x) \le k - i$, i.e., $\dist_G(u_i, x) \le \lfloor (k - i) / W \rfloor = r_i$, so $x \in B_{r_i}(u_i)$.

Conversely, suppose~\eqref{eq:ball-cover} holds. Define a legal burning schedule for rounds $i = 1, \dots, k$ as follows: if $u_i$ is inactive at the start of round $i$, select $u_i$ as the source in round $i$; otherwise, select no source in round $i$. Let $a(v) \in \mathbb{Z}_{>0} \cup \{+\infty\}$ denote the actual activation round of $v$ under this schedule. Then $a(u_i) \le i$ for every $i \in \{1, \dots, k\}$: if $u_i$ was inactive at the start of round $i$, it is activated in round $i$; if it was already active, then $a(u_i) \le i - 1$. Now consider any $x \in V$ and choose $i$ such that $\ell := \dist_G(u_i, x) \le r_i$. Along a shortest path $u_i = y_0, y_1, \dots, y_\ell = x$, each vertex $y_j$ transmits to $y_{j+1}$ in round $a(y_j) + W$, so $a(y_{j+1}) \le a(y_j) + W$. Inductively,
\[
a(x) \le a(u_i) + \ell W \le i + r_i W = i + W\left\lfloor \frac{k - i}{W} \right\rfloor \le k.
\]
Hence every vertex is activated by round $k$, proving $b_W(G) \le k$.
\end{proof}

Note that when $k = qW$ for a positive integer $q$, the multiset of radii $\{r_1, \dots, r_{qW}\}$ consists of each integer $r \in \{0, 1, \dots, q - 1\}$ with multiplicity exactly $W$.

\begin{remark}[Connection to $W$-burning]\label{rem:w-burning}
By~\cite[Theorem~2.6]{AAMR2026}, for uniform delay $W$ we have $b_W(G) \le qW$ if and only if $b_W^{\mathrm{multi}}(G) \le q$, where $b_W^{\mathrm{multi}}(G)$ is the $W$-burning number (activating up to $W$ sources per round with unit transmission delay). Thus our counterexamples equivalently construct trees with $b_W^{\mathrm{multi}}(G) \ge q + 1$ on fewer than $q^2 W$ vertices.
\end{remark}

\section{Disproof of Conjecture~\ref{conj:vwbc}}\label{sec:disproof}

The key idea behind our counterexamples is a simple dual-weighting (counting) obstruction: we partition $V(G)$ into a relatively small connected core $C$ and a large outer subset $L$ of terminal leg vertices such that every ball of radius $r \in \{1, \dots, q-1\}$ intersects $L$ in at most $2$ vertices (rather than the $2r + 1$ vertices achieved on a path).

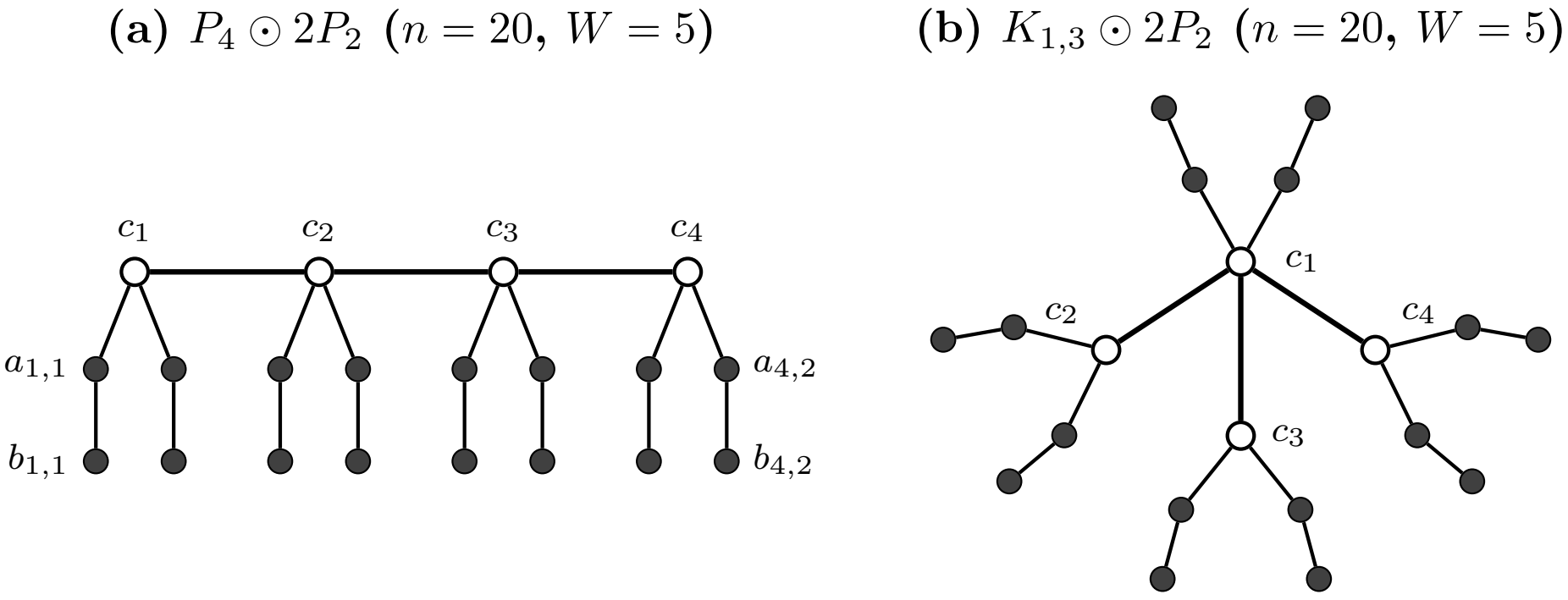
\begin{figure}[t]
\centering
\begin{tikzpicture}[
    scale=0.80,
    core/.style={circle, draw=black, fill=white, thick, inner sep=2.1pt},
    outer/.style={circle, draw=black, fill=black!75, inner sep=1.9pt},
    lbl/.style={font=\scriptsize}
]
\begin{scope}[xshift=0cm]
    \node[font=\small\bfseries] at (2.7, 2.35) {(a) $P_4 \odot 2P_2$ ($n=20$, $W=5$)};
    \foreach \i/\x in {1/0, 2/1.8, 3/3.6, 4/5.4} {
        \node[core] (c\i) at (\x, 0) {};
        \node[lbl, above=3pt] at (c\i) {$c_\i$};
        \node[outer] (a\i1) at (\x-0.38, -0.95) {};
        \node[outer] (b\i1) at (\x-0.38, -1.85) {};
        \draw[thick] (c\i) -- (a\i1) -- (b\i1);
        \node[outer] (a\i2) at (\x+0.38, -0.95) {};
        \node[outer] (b\i2) at (\x+0.38, -1.85) {};
        \draw[thick] (c\i) -- (a\i2) -- (b\i2);
    }
    \draw[very thick] (c1) -- (c2) -- (c3) -- (c4);
    \node[lbl, left=2pt] at (a11) {$a_{1,1}$};
    \node[lbl, left=2pt] at (b11) {$b_{1,1}$};
    \node[lbl, right=2pt] at (a42) {$a_{4,2}$};
    \node[lbl, right=2pt] at (b42) {$b_{4,2}$};
\end{scope}

\begin{scope}[xshift=10.8cm, yshift=-0.15cm]
    \node[font=\small\bfseries] at (0, 2.50) {(b) $K_{1,3} \odot 2P_2$ ($n=20$, $W=5$)};
    \node[core] (k0) at (0, 0.25) {};
    \node[lbl, right=6pt] at (k0) {$c_1$};
    \node[outer] (ka1) at (-0.45, 1.05) {};
    \node[outer] (kb1) at (-0.75, 1.75) {};
    \node[outer] (ka2) at (0.45, 1.05) {};
    \node[outer] (kb2) at (0.75, 1.75) {};
    \draw[thick] (k0) -- (ka1) -- (kb1);
    \draw[thick] (k0) -- (ka2) -- (kb2);

    \foreach \idx/\ang in {2/205, 3/270, 4/335} {
        \node[core] (k\idx) at (\ang:1.45) {};
        \draw[very thick] (k0) -- (k\idx);
        \node[outer] (sa\idx) at ({\ang-15}:2.25) {};
        \node[outer] (sb\idx) at ({\ang-15}:2.95) {};
        \node[outer] (ta\idx) at ({\ang+15}:2.25) {};
        \node[outer] (tb\idx) at ({\ang+15}:2.95) {};
        \draw[thick] (k\idx) -- (sa\idx) -- (sb\idx);
        \draw[thick] (k\idx) -- (ta\idx) -- (tb\idx);
    }
    \node[lbl, above left=2pt] at (k2) {$c_2$};
    \node[lbl, right=3pt] at (k3) {$c_3$};
    \node[lbl, above right=2pt] at (k4) {$c_4$};
\end{scope}
\end{tikzpicture}
\caption{The two unique minimum-order ($n = 20$) tree counterexamples to Conjecture~\ref{conj:vwbc}, both with uniform delay $W = 5$ and $b_5(T) = 11 > 10 = \lceil\sqrt{20\cdot 5}\rceil$. White vertices form the core $C$ ($|C|=4$); filled vertices form the set $L$ ($|L|=16$). Every vertex $u \in V(T)$ satisfies $|B_1(u) \cap L| = 2$.}
\label{fig:min-ce}
\end{figure}

\subsection{Proof of Theorem~\ref{thm:main-counterexamples}}

\begin{proof}[Proof of Theorem~\ref{thm:main-counterexamples}]
\textbf{(a)} Let $H$ be any connected graph on $4$ vertices $C = \{c_1, c_2, c_3, c_4\}$. Form $G = H \odot 2P_2$ by attaching to each $c_i \in C$ two disjoint pendant paths of length $2$, namely $c_i - a_{i,1} - b_{i,1}$ and $c_i - a_{i,2} - b_{i,2}$ (see Figure~\ref{fig:min-ce} for $H \in \{P_4, K_{1,3}\}$). Then $n = |V(G)| = 20$. Set $w(v) = 5$ for all $v \in V(G)$, so $\lceil\sqrt{n\wmax}\rceil = \lceil\sqrt{100}\rceil = 10$.

Define $L = \{a_{i,j}, b_{i,j} : 1 \le i \le 4,\; j \in \{1, 2\}\}$, so $|L| = 16$. Observe that for every vertex $u \in V(G)$:
\begin{itemize}[leftmargin=2em, itemsep=1pt]
    \item if $u = c_i \in C$, then $B_1(c_i) \cap L = \{a_{i,1}, a_{i,2}\}$, since all edges incident to $c_i$ either stay inside $C$ or lead to $a_{i,1}, a_{i,2}$;
    \item if $u \in \{a_{i,j}, b_{i,j}\}$, then $B_1(u) \cap L = \{a_{i,j}, b_{i,j}\}$.
\end{itemize}
Hence $|B_1(u) \cap L| = 2$ and $|B_0(u) \cap L| \le 1$ for every $u \in V(G)$. Suppose for contradiction that $b_5(G) \le 10$. By Proposition~\ref{prop:ball-cover}, $V(G)$ is covered by $5$ balls of radius $1$ and $5$ balls of radius $0$ (since $r_i = \lfloor(10-i)/5\rfloor$ equals $1$ for $1 \le i \le 5$ and $0$ for $6 \le i \le 10$). The union of these balls intersects $L$ in at most
\[
5 \cdot 2 + 5 \cdot 1 = 15 < 16 = |L|
\]
vertices, a contradiction. Therefore $b_5(G) \ge 11$.

To see that $b_5(G) = 11$, note that $G$ contains either $P_4 \odot 2P_2$ or $K_{1,3} \odot 2P_2$ as a spanning tree. When $k = 11$ and $W = 5$, we have $r_1 = 2$, $r_2 = \dots = r_6 = 1$, and $r_7 = \dots = r_{11} = 0$:
\begin{itemize}[leftmargin=2em, itemsep=1pt]
    \item For $P_4 \odot 2P_2$ (with core path $c_1 - c_2 - c_3 - c_4$), $B_2(c_2)$ covers $12$ vertices, namely $C \cup \{a_{1,1}, a_{1,2}, a_{2,1}, b_{2,1}, a_{2,2}, b_{2,2}, a_{3,1}, a_{3,2}\}$. The remaining $8$ vertices are covered by $B_1(a_{4,1}) \supseteq \{a_{4,1}, b_{4,1}\}$, $B_1(a_{4,2}) \supseteq \{a_{4,2}, b_{4,2}\}$, $B_1(b_{1,1})$, $B_1(b_{1,2})$, $B_1(b_{3,1})$, and $B_0(b_{3,2})$.
    \item For $K_{1,3} \odot 2P_2$ (with core center $c_1$), $B_2(c_1)$ covers all $14$ vertices except the $6$ leaves $\{b_{2,1}, b_{2,2}, b_{3,1}, b_{3,2}, b_{4,1}, b_{4,2}\}$, which are trivially covered by the next $6$ balls.
\end{itemize}
By Proposition~\ref{prop:ball-cover} and~\eqref{eq:reduction}, $b_5(G) \le 11$, so $b_5(G) = 11 > 10$.

\medskip
\noindent\textbf{(b)} Let $W \ge 5$ be any integer, and set $n = 4W$, so that $\lceil\sqrt{nW}\rceil = 2W$. Write $4W = 5s + r$ with integers $s \ge 0$ and $0 \le r \le 4$, and let $c = \lceil 4W/5 \rceil$ (so $c = s$ if $r = 0$, and $c = s + 1$ if $r > 0$). Construct a tree $T(W)$ on $n = 4W$ vertices by starting with a core path $C = \{c_1, \dots, c_c\}$, attaching two pendant paths of length $2$ to each of $c_1, \dots, c_s$, and if $r > 0$, attaching to $c_{s+1}$:
\begin{itemize}[leftmargin=2em, itemsep=1pt]
    \item no legs if $r = 1$;
    \item one pendant vertex ($P_1$) if $r = 2$;
    \item one pendant path of length $2$ ($P_2$) if $r = 3$;
    \item one pendant $P_2$ and one pendant $P_1$ if $r = 4$.
\end{itemize}
Let $L = V(T(W)) \setminus C$, so $|L| = 4W - c$. By construction, every core vertex has at most $2$ neighbors in $L$ and every component of $T(W)[L]$ has size at most $2$; hence $|B_1(u) \cap L| \le 2$ and $|B_0(u) \cap L| \le 1$ for every $u \in V(T(W))$. In $k = 2W$ rounds with uniform delay $W$, Proposition~\ref{prop:ball-cover} gives $W$ balls of radius $1$ and $W$ balls of radius $0$, which together cover at most $2W + W = 3W$ vertices of $L$. Since $W \ge 5$ is equivalent to $4W \le 5(W - 1)$, we have $c = \lceil 4W/5 \rceil \le W - 1$, and therefore
\[
|L| = 4W - c \ge 3W + 1 > 3W.
\]
Hence $b_W(T(W)) \ge 2W + 1 > 2W = \lceil\sqrt{nW}\rceil$.
\end{proof}

\subsection{General $q$-Legged Trees and Proof of Theorem~\ref{thm:asymptotic-lb}}

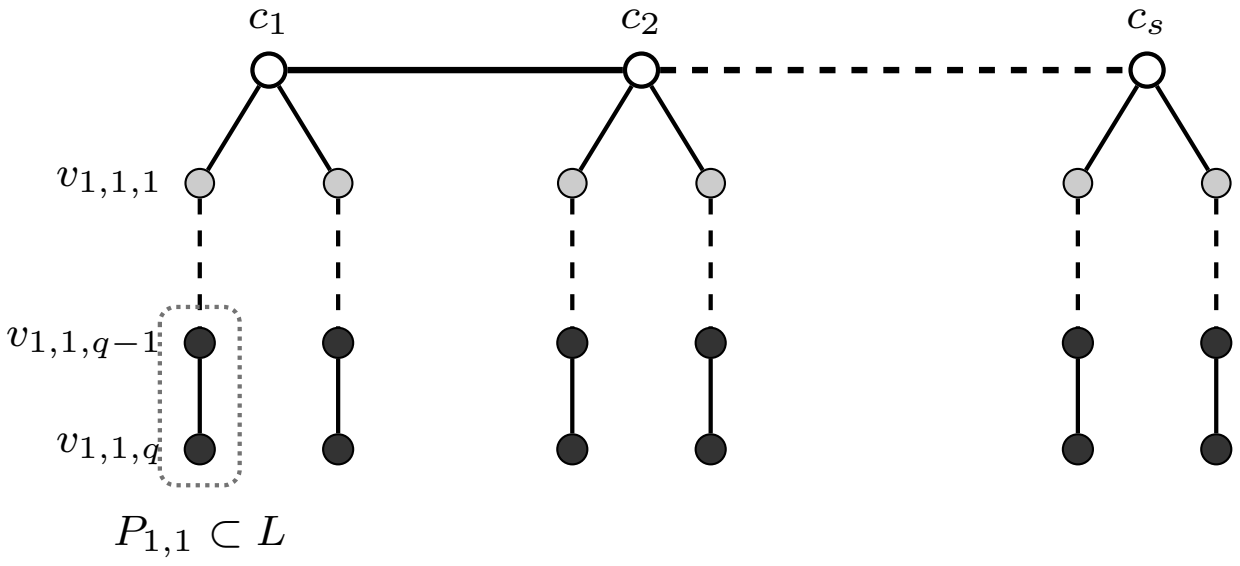
\begin{figure}[t]
\centering
\begin{tikzpicture}[
    scale=0.88,
    core/.style={circle, draw=black, fill=white, thick, inner sep=2.2pt},
    mid/.style={circle, draw=black, fill=black!20, inner sep=1.9pt},
    outer/.style={circle, draw=black, fill=black!80, inner sep=2.0pt},
    lbl/.style={font=\scriptsize}
]
\foreach \i/\x/\clbl in {1/0/$c_1$, 2/2.8/$c_2$, 3/6.6/$c_s$} {
    \node[core] (c\i) at (\x, 0) {};
    \node[lbl, above=3pt] at (c\i) {\clbl};
    \foreach \j/\dx in {1/-0.52, 2/0.52} {
        \node[mid] (m\i\j) at (\x+\dx, -0.85) {};
        \node[outer] (p\i\j) at (\x+\dx, -2.05) {};
        \node[outer] (q\i\j) at (\x+\dx, -2.85) {};
        \draw[thick] (c\i) -- (m\i\j);
        \draw[thick, dashed] (m\i\j) -- (p\i\j);
        \draw[thick] (p\i\j) -- (q\i\j);
    }
}
\draw[very thick] (c1) -- (c2);
\draw[very thick, dashed] (c2) -- (c3);

\node[lbl, left=3pt] at (m11) {$v_{1,1,1}$};
\node[lbl, left=3pt] at (p11) {$v_{1,1,q-1}$};
\node[lbl, left=3pt] at (q11) {$v_{1,1,q}$};
\draw[rounded corners=3pt, draw=black!55, densely dotted, thick] (-0.82,-1.78) rectangle (-0.22,-3.12);
\node[lbl, below=2pt] at (-0.52, -3.12) {$P_{1,1} \subset L$};
\end{tikzpicture}
\caption{The tree $T^{(q)}_s$ ($q \ge 2$) of order $n = (2q+1)s$. Only the last two vertices $P_{i,j} = \{v_{i,j,q-1}, v_{i,j,q}\}$ of each leg belong to $L$ (filled black), so $|L| = 4s$ and $|B_r(u) \cap L| \le 2$ for every $u \in V(T^{(q)}_s)$ and every $1 \le r \le q - 1$.}
\label{fig:q-leg}
\end{figure}

For integers $q \ge 2$ and $s \ge 1$, let $T^{(q)}_s$ be the tree obtained from a core path $C = \{c_1, \dots, c_s\}$ by attaching two disjoint pendant paths of length $q$ to each vertex $c_i$:
\[
c_i - v_{i,j,1} - v_{i,j,2} - \dots - v_{i,j,q} \qquad (1 \le i \le s,\; j \in \{1, 2\}).
\]
Then $T^{(q)}_s$ has order $n = (2q + 1)s$. (When $q = 2$, $T^{(2)}_s = P_s \odot 2P_2$.) Define the terminal-pair set
\[
L = \bigcup_{i=1}^{s} \bigcup_{j=1}^{2} P_{i,j}, \qquad \text{where } P_{i,j} = \{v_{i,j,q-1},\, v_{i,j,q}\},
\]
so that $|L| = 4s$ (see Figure~\ref{fig:q-leg}). Note that because $q \ge 2$, the sets $P_{i,j}$ are pairwise disjoint and disjoint from $C$.

\begin{lemma}\label{lem:q-ball-cap}
For every $u \in V(T^{(q)}_s)$ and every integer $r$ with $1 \le r \le q - 1$,
\[
|B_r(u) \cap L| \le 2.
\]
\end{lemma}

\begin{proof}
Consider any two distinct legs $(i, j) \ne (i', j')$. The unique path in $T^{(q)}_s$ from $P_{i,j}$ to $P_{i',j'}$ travels from $v_{i,j,q-1}$ to $c_i$ (distance $q - 1$), from $c_i$ to $c_{i'}$ (distance $\ge 0$), and from $c_{i'}$ to $v_{i',j',q-1}$ (distance $q - 1$). Thus $\dist(x, y) \ge 2(q - 1)$ for all $x \in P_{i,j}$ and $y \in P_{i',j'}$.

If $1 \le r \le q - 2$, then $2r \le 2q - 4 < 2(q - 1)$, so by the triangle inequality $B_r(u)$ can intersect at most one pair $P_{i,j}$, giving $|B_r(u) \cap L| \le |P_{i,j}| = 2$.

Now suppose $r = q - 1$:
\begin{itemize}[leftmargin=2em, itemsep=1pt]
    \item If $u = c_i \in C$, then $\dist(c_i, v_{i,j,q-1}) = q - 1$ and $\dist(c_i, v_{i,j,q}) = q > q - 1$ for $j \in \{1,2\}$, while for every $i' \ne i$ and every $y \in P_{i',j'}$, $\dist(c_i, y) \ge \dist(c_i, c_{i'}) + (q - 1) \ge q$. Hence $B_{q-1}(c_i) \cap L = \{v_{i,1,q-1}, v_{i,2,q-1}\}$, which has size $2$.
    \item If $u \notin C$, then $u$ lies on a unique leg $(i_0, j_0)$ at distance $d \ge 1$ from $c_{i_0}$. For any other leg $(i', j') \ne (i_0, j_0)$ and any $y \in P_{i',j'}$, the path from $u$ to $y$ passes through $c_{i_0}$ and $c_{i'}$, so $\dist(u, y) \ge d + (q - 1) \ge q > q - 1$. Therefore $B_{q-1}(u) \cap L \subseteq P_{i_0, j_0}$, so $|B_{q-1}(u) \cap L| \le 2$. \qedhere
\end{itemize}
\end{proof}

\begin{proof}[Proof of Theorem~\ref{thm:asymptotic-lb}]
In $k = qW$ rounds with uniform delay $W$, Proposition~\ref{prop:ball-cover} gives $W$ balls of each radius $r \in \{0, 1, \dots, q - 1\}$. By Lemma~\ref{lem:q-ball-cap} and the trivial bound $|B_0(u) \cap L| \le 1$, any $qW$ such balls cover at most
\[
W \cdot 1 + (q - 1)W \cdot 2 = (2q - 1)W
\]
vertices of $L$. Choosing $s = \lfloor \frac{2q-1}{4}W \rfloor + 1$ ensures $|L| = 4s > (2q - 1)W$, so $b_W(T^{(q)}_s) \ge qW + 1$.

On the other hand, $s \le \frac{2q-1}{4}W + 1$, so the order $n = (2q + 1)s$ satisfies
\begin{equation}\label{eq:n-upper}
n \le (2q + 1)\!\left(\frac{2q - 1}{4}W + 1\right) = \left(q^2 - \frac{1}{4}\right)W + (2q + 1).
\end{equation}

\textbf{(a)} Setting $q = 2$ in~\eqref{eq:n-upper} gives $n \le \frac{15}{4}W + 5$ while $b_W(T^{(2)}_s) \ge 2W + 1$. Letting $W \to \infty$,
\[
\frac{b_W(T^{(2)}_s)}{\sqrt{nW}} \ge \frac{2W + 1}{\sqrt{\left(\frac{15}{4}W + 5\right)W}} \longrightarrow \frac{4}{\sqrt{15}} \approx 1.032795.
\]

\textbf{(b)} Multiply~\eqref{eq:n-upper} by $W$:
\[
nW \le q^2 W^2 - B, \qquad B := \frac{1}{4}W^2 - (2q + 1)W.
\]
Whenever $W > 4(2q + 1)$, we have $0 < B < \frac{1}{4}W^2 < q^2 W^2$ (as $q \ge 2$). Using the elementary inequality $\sqrt{A^2 - B} \le A - \frac{B}{2A}$ for $0 \le B \le A^2$ with $A = qW$, we obtain
\[
\sqrt{nW} \le qW - \frac{W^2/4 - (2q+1)W}{2qW} = qW - \frac{W - 4(2q+1)}{8q}.
\]
Since $qW \in \mathbb{Z}$, taking ceilings gives $\lceil\sqrt{nW}\rceil \le qW - \lfloor \frac{W - 4(2q+1)}{8q} \rfloor$, and thus
\[
b_W(T^{(q)}_s) - \left\lceil \sqrt{nW} \right\rceil \ge (qW + 1) - \left(qW - \left\lfloor \frac{W - 4(2q+1)}{8q} \right\rfloor\right) = 1 + \left\lfloor \frac{W - 4(2q+1)}{8q} \right\rfloor.
\]
Finally, given any $\alpha \in (\frac{1}{3}, 1)$, set $\gamma = \frac{2\alpha}{1 - \alpha} > 1$ and choose $W = \lfloor q^\gamma \rfloor$ as $q \to \infty$. Then $W / q = \Theta(q^{\gamma - 1}) \to \infty$, $n = \Theta(q^2 W) = \Theta(q^{\gamma + 2})$, so $W = \Theta(n^{\gamma/(\gamma+2)}) = \Theta(n^\alpha) = o(n)$, while the additive excess is $\Omega(W / q) = \Omega(q^{\gamma - 1}) = \Omega\!\left(n^{(3\alpha - 1)/2}\right) \to \infty$.
\end{proof}

\subsection{Exact Minimality for $n \le 20$}\label{sec:minimality}

To verify whether smaller counterexamples exist, we performed an exhaustive check over all unlabeled trees of order $2 \le n \le 20$ (code in the ancillary file \texttt{verify\_trees.cpp}). By~\eqref{eq:reduction}, Conjecture~\ref{conj:vwbc} holds for all connected graphs of order $n$ if and only if $b_W(T) \le \lceil\sqrt{nW}\rceil$ for every tree $T$ of order $n$ and every integer $W \ge 1$. Note that:
\begin{itemize}[leftmargin=2em, itemsep=1pt]
    \item if $W \ge n - 1$, then $\lceil\sqrt{nW}\rceil \ge \lceil\sqrt{n(n-1)}\rceil = n \ge b_W(T)$;
    \item if $W = n - 2$ and $n \ge 3$, then $\lceil\sqrt{n(n-2)}\rceil = n - 1$, while activating any vertex in round $1$ activates a neighbor in round $n - 1$ and the remaining $n - 2$ vertices can be selected in rounds $2, \dots, n - 1$, so $b_W(T) \le n - 1$.
\end{itemize}
Thus it suffices to test $1 \le W \le n - 3$ for each tree of order $n \ge 4$.

Generating all rooted trees of order $n$ via the constant-time Beyer--Hedetniemi algorithm~\cite{BH1980} and filtering to centroid-rooted trees visits every unlabeled tree at least once (and at most twice). For each tree $T$ and $W$ with $k = \lceil\sqrt{nW}\rceil$:
\begin{itemize}[leftmargin=2em, itemsep=1pt]
    \item when $k \le 2W$, Proposition~\ref{prop:ball-cover} reduces $b_W(T) \le k$ to $\max_{|S| \le k - W} |N[S]| + W \ge n$, which is decided exactly in $O(n(k-W)^2)$ time by bottom-up tree dynamic programming;
    \item when $k > 2W$, we apply a greedy ball-covering check followed by exact branch-and-bound bitmask search over the undominated balls of radii $r_i \ge 1$.
\end{itemize}
Across all $518{,}918$ non-isomorphic trees of order $2 \le n \le 19$ (OEIS~\texttt{A000055}), zero counterexamples exist for any $W \ge 1$; hence Conjecture~\ref{conj:vwbc} holds for \emph{every} connected vertex-weighted graph of order $n \le 19$. Among all $823{,}065$ non-isomorphic trees of order $n = 20$, there are exactly two counterexamples: $P_4 \odot 2P_2$ and $K_{1,3} \odot 2P_2$, both uniquely at $W = 5$ (and both verified by direct round-by-round simulation of Definition~2.1).

\section{Improved General Upper Bounds}\label{sec:upper-bounds}

We now prove Theorem~\ref{thm:upper-bounds}, improving the unconditional bound $b_w(G) < 2\sqrt{n\wmax}$ of~\cite[Theorem~3.2]{AAMR2026}.

\subsection{An Elementary Bound via Deepest-Subtree Pruning}

\begin{lemma}\label{lem:pruning}
Let $T$ be a tree of order $n \ge 1$ with uniform delay $W \ge 1$, and let $k \ge 1$ be an integer satisfying
\[
S_1(k, W) := \sum_{i=1}^{k} \left(\left\lfloor \frac{k - i}{W} \right\rfloor + 1\right) \ge n.
\]
Then $b_W(T) \le k$.
\end{lemma}

\begin{proof}
Set $r_i = \lfloor(k - i)/W\rfloor$ for $1 \le i \le k$, so $r_1 \ge r_2 \ge \dots \ge r_k = 0$. Fix an arbitrary root $\rho \in V(T)$. We iteratively construct centers $u_1, \dots, u_k \in V(T)$ while maintaining a rooted subtree $T_{\mathrm{rem}} \subseteq T$ (initially $T_{\mathrm{rem}} = T$) containing $\rho$ whenever nonempty:

For $i = 1, \dots, k$:
\begin{itemize}[leftmargin=2em, itemsep=1pt]
    \item If $V(T_{\mathrm{rem}}) = \emptyset$, set $u_i = \rho$.
    \item Otherwise, let $v \in V(T_{\mathrm{rem}})$ maximize $\dist_{T_{\mathrm{rem}}}(\rho, v)$.
    \begin{itemize}[leftmargin=1.5em, itemsep=1pt]
        \item \emph{Case 1:} $\dist_{T_{\mathrm{rem}}}(\rho, v) \le r_i$. Set $u_i = \rho$. Every vertex of $T_{\mathrm{rem}}$ lies in $B_{r_i}(\rho)$, so we cover all remaining vertices and set $T_{\mathrm{rem}} := \emptyset$.
        \item \emph{Case 2:} $\dist_{T_{\mathrm{rem}}}(\rho, v) > r_i$. Let $u_i \ne \rho$ be the unique ancestor of $v$ in $T_{\mathrm{rem}}$ at distance $r_i$ from $v$, and let $U_i$ be the subtree of $T_{\mathrm{rem}}$ rooted at $u_i$. For every $x \in U_i$, maximality of $\dist(\rho, v)$ implies
        \[
        \dist(\rho, u_i) + \dist(u_i, x) = \dist(\rho, x) \le \dist(\rho, v) = \dist(\rho, u_i) + r_i,
        \]
        so $\dist(u_i, x) \le r_i$ and hence $U_i \subseteq B_{r_i}(u_i)$. Moreover, $U_i$ contains the $r_i + 1$ vertices on the path from $u_i$ to $v$, so $|U_i| \ge r_i + 1$. Because $u_i \ne \rho$, deleting $U_i$ leaves a nonempty connected subtree $T_{\mathrm{rem}} := T_{\mathrm{rem}} \setminus U_i$ still containing $\rho$.
    \end{itemize}
\end{itemize}
If Case~1 never occurs during steps $1, \dots, k - 1$, then before step $k$ the number of remaining vertices is at most
\[
n - \sum_{i=1}^{k-1} |U_i| \le n - \sum_{i=1}^{k-1} (r_i + 1) \le r_k + 1 = 1.
\]
Thus $T_{\mathrm{rem}}$ consists solely of $\{\rho\}$, so Case~1 triggers at step $k$ (as $r_k = 0$) and covers $\rho$. Therefore $V(T) = \bigcup_{i=1}^{k} B_{r_i}(u_i)$, and Proposition~\ref{prop:ball-cover} yields $b_W(T) \le k$.
\end{proof}

\begin{proof}[Proof of Theorem~\ref{thm:upper-bounds}(a)]
By~\eqref{eq:reduction}, it suffices to bound $b_W(T)$ for a spanning tree $T$ of $G$. Trivially $b_W(T) \le n$. For any integer $k \ge 1$, write $k = qW + t$ with integers $q \ge 0$ and $0 \le t < W$. Then
\[
S_1(k, W) = k + \sum_{j=0}^{k-1}\left\lfloor \frac{j}{W} \right\rfloor = (qW + t) + \frac{q(q-1)}{2}W + tq.
\]
Multiplying by $2W$ yields the exact identity
\begin{align*}
2W \cdot S_1(k, W) &= q^2 W^2 + qW^2 + 2tqW + 2tW \\
                   &= (qW + t)(qW + t + W) + t(W - t) = k(k + W) + t(W - t).
\end{align*}
Since $t(W - t) \ge 0$, we have $S_1(k, W) \ge \frac{k(k + W)}{2W}$. Setting $k = \left\lceil \frac{\sqrt{8nW + W^2} - W}{2} \right\rceil$ gives $k(k + W) \ge 2nW$, hence $S_1(k, W) \ge n$, so Lemma~\ref{lem:pruning} implies $b_W(T) \le k$. Finally,
\[
\frac{\sqrt{8nW + W^2} - W}{2} = \sqrt{2nW + \frac{W^2}{4}} - \frac{W}{2} < \sqrt{2nW},
\]
so $k \le \lceil\sqrt{2nW}\rceil$.
\end{proof}

\subsection{Balancing with Spanning-Tree Subdivision}

\begin{lemma}[Subdivision rounding]\label{lem:subdivision}
Let $T$ be a tree of order $n \ge 1$ and $W \ge 1$ an integer. Let $T^{(W)}$ denote the unweighted tree obtained by subdividing each edge of $T$ into a path of length $W$ (inserting $W - 1$ internal vertices per edge). Then $|V(T^{(W)})| = nW - W + 1 \le nW$ and
\[
b_W(T) \le b(T^{(W)}) + \left\lfloor \frac{W}{2} \right\rfloor.
\]
\end{lemma}

\begin{proof}
Clearly $|V(T^{(W)})| = n + (n - 1)(W - 1) = nW - W + 1 \le nW$, and $\dist_{T^{(W)}}(u, v) = W \cdot \dist_T(u, v)$ for all $u, v \in V(T)$. Every vertex $x \in V(T^{(W)})$ lies either in $V(T)$ or on the length-$W$ path replacing some edge $uv \in E(T)$; in either case there exists $\pi(x) \in V(T)$ with $\dist_{T^{(W)}}(x, \pi(x)) \le \lfloor W / 2 \rfloor$.

Let $m = b(T^{(W)})$ and let $(x_1, \dots, x_m)$ be an optimal unweighted burning sequence of $T^{(W)}$, so that for every $v \in V(T) \subseteq V(T^{(W)})$ there exists $i \in \{1, \dots, m\}$ with $i + \dist_{T^{(W)}}(x_i, v) \le m$. Set $k = m + \lfloor W / 2 \rfloor$, define $u_i = \pi(x_i)$ for $1 \le i \le m$, and choose $u_i \in V(T)$ arbitrarily for $m < i \le k$. For any $v \in V(T)$, taking the same $i \in \{1, \dots, m\}$, the triangle inequality in $T^{(W)}$ gives
\begin{align*}
i + W \cdot \dist_T(u_i, v) &= i + \dist_{T^{(W)}}(\pi(x_i), v) \\
                            &\le i + \dist_{T^{(W)}}(x_i, v) + \dist_{T^{(W)}}(\pi(x_i), x_i) \le m + \left\lfloor \frac{W}{2} \right\rfloor = k.
\end{align*}
Thus $\dist_T(u_i, v) \le \lfloor (k - i) / W \rfloor$, so $V(T) = \bigcup_{i=1}^k B_{\lfloor (k-i)/W \rfloor}(u_i)$, and Proposition~\ref{prop:ball-cover} gives $b_W(T) \le k$.
\end{proof}

\begin{proof}[Proof of Theorem~\ref{thm:upper-bounds}(b) and (c)]
Let $T$ be a spanning tree of $G$, $W = \wmax$, and $\alpha = W / n > 0$. If $\alpha \ge 1$, then $b_w(G) \le n \le \sqrt{nW}$, which is strictly smaller than both claimed bounds. Assume now that $0 < \alpha < 1$.

\textbf{(b)} By Bastide et al.~\cite[Theorem~1]{BBBCKPR2023}, $b(T^{(W)}) \le \sqrt{\frac{4}{3}|V(T^{(W)})|} + 1 \le \sqrt{\frac{4}{3}nW} + 1$. Combining Lemma~\ref{lem:subdivision} with Theorem~\ref{thm:upper-bounds}(a) (using $\lceil x \rceil < x + 1$ and $\lfloor W/2 \rfloor \le W/2$) yields
\[
b_w(G) \le \min\!\left(\frac{\sqrt{8nW + W^2} - W}{2},\; \sqrt{\frac{4}{3}nW} + \frac{W}{2}\right) + 1 = \min\bigl(f_1(\alpha), f_2(\alpha)\bigr)\sqrt{nW} + 1,
\]
where
\[
f_1(\alpha) = \frac{\sqrt{8 + \alpha} - \sqrt{\alpha}}{2}, \qquad f_2(\alpha) = \frac{2}{\sqrt{3}} + \frac{\sqrt{\alpha}}{2}.
\]
On $(0, \infty)$, $f_1'(\alpha) = \frac{1}{4}\bigl((8+\alpha)^{-1/2} - \alpha^{-1/2}\bigr) < 0$ and $f_2'(\alpha) = \frac{1}{4}\alpha^{-1/2} > 0$, so $\min(f_1(\alpha), f_2(\alpha))$ achieves its unique global maximum where $f_1(\alpha^*) = f_2(\alpha^*)$. Squaring $\sqrt{8 + \alpha^*} = \frac{4}{\sqrt{3}} + 2\sqrt{\alpha^*}$ yields $9\alpha^* + 16\sqrt{3}\sqrt{\alpha^*} - 8 = 0$, whose unique positive root is $\sqrt{\alpha^*} = \frac{2(\sqrt{66} - 4\sqrt{3})}{9} \approx 0.26575$, giving
\[
f_2(\alpha^*) = \frac{2}{\sqrt{3}} + \frac{\sqrt{66} - 4\sqrt{3}}{9} = \frac{\sqrt{66} + 2\sqrt{3}}{9} \approx 1.28757.
\]

\textbf{(c)} For $n = 1$, $b_w(G) = 1 = o(\sqrt{nW})$ as $nW \to \infty$. For $n \ge 2$, we have $|V(T^{(W)})| = (n - 1)W + 1 \ge \frac{1}{2}nW \to \infty$ as $nW \to \infty$. By the asymptotic burning theorem of Norin and Turcotte~\cite{NT2024}, $b(T^{(W)}) \le (1 + o(1))\sqrt{|V(T^{(W)})|} \le (1 + o(1))\sqrt{nW}$. Balancing Lemma~\ref{lem:subdivision} with Theorem~\ref{thm:upper-bounds}(a) gives
\[
\frac{b_w(G)}{\sqrt{nW}} \le \min\!\left(f_1(\alpha),\; 1 + \frac{\sqrt{\alpha}}{2}\right) + o(1).
\]
Solving $f_1(\alpha_0) = 1 + \frac{\sqrt{\alpha_0}}{2}$ yields $3\alpha_0 + 8\sqrt{\alpha_0} - 4 = 0$, so $\sqrt{\alpha_0} = \frac{2\sqrt{7} - 4}{3} \approx 0.43050$ and
\[
1 + \frac{\sqrt{\alpha_0}}{2} = \frac{\sqrt{7} + 1}{3} \approx 1.21525. \qedhere
\]
\end{proof}

\section{Concluding Remarks and Open Questions}

Theorems~\ref{thm:asymptotic-lb} and~\ref{thm:upper-bounds} confine the extremal asymptotic constant
\[
C^* := \limsup_{n, \wmax \to \infty} \frac{b_w(G)}{\sqrt{n\wmax}}
\]
(taken over all connected vertex-weighted graphs $G$ of order $n$) to the interval
\[
1.0328 \approx \frac{4}{\sqrt{15}} \;\le\; C^* \;\le\; \frac{\sqrt{7} + 1}{3} \approx 1.2153.
\]
Two natural open problems remain:

\begin{question}
What is the exact value of $C^*$? In particular, does $C^* = 4/\sqrt{15}$?
\end{question}

Note that deciding whether $b_W(G) > 2W$ at $n = 4W$ reduces to minimizing $\max_{|S| = W} |N[S]|$ over connected graphs of order $n$, connecting the $q = 2$ regime directly to partial domination in trees.

\begin{question}
Does Conjecture~\ref{conj:vwbc} hold for fixed small values $\wmax \in \{2, 3, 4\}$ (and all $n$), or more generally whenever $\wmax = O(n^{1/3})$?
\end{question}

Our constructions in Theorem~\ref{thm:main-counterexamples} and Theorem~\ref{thm:asymptotic-lb} leave $\wmax \in \{2, 3, 4\}$ open (while $\wmax = 1$ is the classical Burning Number Conjecture) and require $\wmax \gg n^{1/3}$ to produce an excess over $\lceil\sqrt{n\wmax}\rceil$. Note also that our counterexamples all contain at least $4$ vertices of degree at least $3$, leaving intact the spider question posed in Section~5 of~\cite{AAMR2026}.

\end{document}